\documentclass[11pt,a4paper]{article}
\usepackage[T1]{fontenc}
\usepackage{lmodern}
\usepackage{amsmath,amssymb,amsfonts}
\usepackage{xcolor}
\usepackage[margin=24mm]{geometry}
\usepackage{array}
\usepackage{graphicx}
\newenvironment{relations}{\left\{\begin{array}{@{}>{\displaystyle}l@{}}}{\end{array}\right.}
\renewcommand{\Bbb}[1]{\mathbb{#1}}
\renewcommand{\frak}[1]{\mathfrak{#1}}
\def\grt{{\frak{grt}_1}}
\def\ogrt{{\overline{\frak{grt}}_1}}
\def\grtQ{{\frak{grt}_1^\Q}}
\def\gm{{\frak{g}^{\frak{m}}}}

\def\t{{\frak{t}}}
\def\f{{\frak{f}}}
\def\Q{{\Bbb Q}}
\def\Z{{\Bbb Z}}
\def\F{{\Bbb F}}
\def\val{{\rm val}}
\def\grtZ{{\frak{grt}_1^\Z}}
\def\grtR{{\frak{grt}_1^R}}
\def\grtF{{\frak{grt}_1^{\F_2}}}

\def\ad{{\rm{ad}}}

\def\gr{{\rm{gr}}}
\def\Lie{{\rm{Lie}}}

\def\dim{{\rm{dim}}}
\def\wt{{\rm{wt}}}
\def\FABC{{\F_2\langle A,B,C\rangle}}
\def\LABC{{\Lie_{\F_2}(A,B,C)}}
\title{\textbf{A simplified version of OpenAI's proof of the
Deligne-Drinfeld conjecture}}
\author{B.~Enriquez\thanks{IRMA, Universit\'e de Strasbourg, Strasbourg, France}
\quad and \quad L.~Schneps\thanks{CNRS, Sorbonne Universit\'e, Paris, France}}
\date{}
\begin{document}
\makeatletter
\renewcommand{\@fnsymbol}[1]{\ensuremath{\ifcase#1\or *\or **\else \@ctrerr\fi}}
\makeatother
\maketitle
\setcounter{footnote}{0}
\begin{abstract}
The Deligne-Drinfeld conjecture was recently proved by OpenAI; later, Willwacher (arXiv:\allowbreak{}2610.15592) proposed a simplification of this proof consisting in two parts, 
of which we propose an alternative version. 
Regarding the first part, our argument, inspired by the OpenAI paper, is 
based on a Lie subalgebra $T_4$ over $\F_2$ of the 
Lie algebra of primitive elements in $U\t_4$ (where $\t_4$ is the infinitesimal braid Lie 
algebra with four strands) equipped with a certain decreasing filtration 
(the `$u$-filtration'), and an elementary computation in a suitable quotient of the associated 
graded Lie algebra. For the second part, we adapt an argument from the first version of 
Willwacher's paper. 
\end{abstract}
\vskip .6cm
Let $\Lie_\Q(x,y)$ denote the free Lie algebra on two generators over $\Q$, and for $n\ge 2$, 
let $\t_n^\Q$ denote the planar braid Lie algebra on $n$ strands over $\Q$
generated by elements $t_{ij}$ with $1\le i\ne j\le n$,
subject to the relations
\[
t_{ji}=t_{ij},\ \ \ [t_{ij},t_{ik}+t_{jk}]=0,\ \ \ [t_{ij},t_{kl}]=0
\]
whenever $i,j,k$ are all distinct resp.~$\{i,j\}\cap \{k,l\}=\emptyset$.

The space $\grt$, first defined by V.G.~Drinfeld [D] and Y.~Ihara [I], 
was shown by H.~Furusho [F] to be equal to the subspace of $\Lie_\Q(x,y)$ 
consisting of solutions with no components of degree $<3$ of the 
{\itshape pentagon relation} in $\t_4^\Q$:
\begin{equation}
\psi(t_{12},t_{23})+\psi(t_{34},t_{13}+t_{23})+\psi(t_{23}+t_{24},t_{12})
+\psi(t_{23},t_{34})+\psi(t_{12}+t_{13},t_{24}+t_{34})=0.
\tag{1}
\end{equation}
It was shown in [D,I] that $\grt$ is a Lie algebra under the {\itshape Ihara 
bracket} defined by $\{f,g\}=D_f(g)-D_g(f)+[f,g]$, where $D_f$ is the
derivation of $\Lie_\Q(x,y)$ given by $D_f(x)=0$, $D_f(y)=[y,f]$.
The Lie algebra $\grt$ is graded by weight, i.e.~by the degree in $x$ and
$y$; we write $\grt[n]$ for the weight $n$ part. It also possesses
a decreasing filtration by the depth, i.e.~by the minimal degree in $y$ (or $y$-valuation).
It was shown by Drinfeld that $\grt$ contains an element of depth 1 in each 
odd weight $\ge 3$. The Deligne-Drinfeld conjecture (see [De,D]) states that 
$\grt$ is freely generated, as a graded Lie algebra, by a depth 1 generator 
in each odd weight $n\ge 3$. 

On the other hand, the {\itshape motivic Lie algebra} $\gm$ is known to have precisely this 
structure, and it was shown by A.~Goncharov [G] that there is a graded Lie algebra 
morphism $\gm\rightarrow \grt$, and by F.~Brown [B] that this morphism is in fact
injective, so that the Deligne-Drinfeld conjecture is equivalent to 
the isomorphism $\gm\simeq \grt$.  The existence of the injective morphism
shows that for a free graded Lie algebra $\Lie_\Q(\sigma_3,\sigma_5,\ldots)$
with one generator in each odd weight $\ge 3$, we have the dimension inequality
\begin{equation}
\forall n\geq 0,\quad 
\dim\,\Lie_\Q(\sigma_3,\sigma_5,\ldots)_n\le \dim\,\grt[n].
\tag{2}
\end{equation}
In October 2026, OpenAI released a proof that the lower bound
in (2) also provides an upper bound for $\dim\,\grt[n]$, thereby proving
the Deligne-Drinfeld conjecture.
\vskip .3cm
\noindent {\bfseries Main Theorem.} [OAI] {\itshape For $n\ge 3$, we have the upper bound
\[
\dim\,\grt[n]\le \dim\,\Lie_\Q(\sigma_3,\sigma_5,\ldots)_n.
\]}\par
\noindent {\bfseries Corollary.} {\itshape We have the isomorphism $
\gm\simeq \grt.$}
\vskip .1cm
The OpenAI proof, based on the new ideas of reduction to characteristic 2
and the use of a new filtration, was rapidly streamlined by T.~Willwacher in 
[W]; soon after, an alternative proof, but still relying on reduction to 
characteristic 2, was given by M.~Hirose in [H]. 
The OpenAI proof is easily reduced to three propositions. 
The first is easy 
to prove, but a few days of work by human mathematicians showed that the 
OpenAI proofs of the second and third propositions are unnecessarily technical. 
Willwacher's short proof of the second proposition  relies on a ``strange representation'' which is also the product 
of work with AI, and which seems to spring from nowhere. In the present paper, 
we give a proof of the second proposition within the initial framework of
the OpenAI paper, namely filtrations of free and braid Lie algebras.
For the third proposition, we remain in the same framework, and give 
an adaptation of Willwacher's proof in the first version of [W].
\vskip .3cm
\noindent {\bfseries Acknowledgements.} The authors are grateful to Anton
Alekseev and Florian Naef for organising the meeting at Trinity College Dublin 
at which this paper was conceived, and in particular for arranging and participating in several interesting discussions related to the topic. Our exchanges with Thomas Willwacher were particularly fruitful in both directions,  for which we warmly thank him. Finally, we are grateful to Pierre Lochak for invaluable counsel during the writing-up.
\vskip .3cm
\noindent {\bfseries \S 1. Background setup for the proof.} 
For any commutative ring $R$, we define $\Lie_R(x,y)$ and $\t_4^R$ to be the 
free Lie algebra and the braid Lie algebra defined as above but over the ring 
$R$, and we define $\grtR\subset \Lie_R(x,y)$ to be the space of solutions to (1) 
inside $\t_4^R$, again with no components of weight $<3$ (in particular $\grt=\grtQ$). 
Like $\grt$, the space $\grtR$ is graded by weight and we write $\grtR[n]$ for the 
weight $n$ part. Observe that removing one strand from the identity (1) yields the 
{\itshape symmetry relation} for all $\psi\in \grtR$:
\begin{equation}
\psi(x,y)+\psi(y,x)=0.
\tag{3}
\end{equation} 
Let $\F_2=\Z/2\Z$, and consider the Lie algebra $\Lie_{\F_2}(x,y)$ inside its 
universal enveloping algebra, the free associative algebra $\F_2\langle x,y\rangle$ 
(cf.~Ch. II \S 2.6, Prop.~3 and \S 3.1, Thm.~1 of [Bo]). Let $\Lie_{\F_2}(x,y)_n$ 
resp.~$\F_2\langle x,y\rangle_n$ denote the subspace of elements of homogeneous 
weight $n$ (i.e.~homogeneous degree $n$ in $x,y$).  From now until the end of this 
article, we write $\t_4$ for $\t_4^{\F_2}$.
\vskip .3cm
\noindent {\bfseries Definition.}  Let $\ogrt$ denote the subspace of $\Lie_{\F_2}(x,y)$ 
defined as the image of the subspace $\grtZ\subset \Lie_\Z(x,y)$ 
under the reduction map $\Lie_\Z(x,y)\rightarrow\Lie_{\F_2}(x,y)$. 
\footnote[1]{
It will be proved in \S3.1 that $\overline{\grt}=\grtZ/2\grtZ=\grtZ\otimes\F_2$} 
Again we write $\ogrt[n]$ for the graded part of $\ogrt$ of weight $n$. 
\vskip .3cm
There is a natural inclusion $\ogrt\subseteq\grtF$, which follows from specializing to 
$\Z\to\F_2$ the fact that any ring morphism 
$R\to R'$ yields a Lie algebra map $\frak{grt}_1^R\to\frak{grt}_1^{R'}$
and from the fact that both sides of this inclusion are subspaces of 
$\Lie_{\F_2}(x,y)$.
\vskip .3cm
\noindent {\bfseries The Lie algebra $\LABC$.} Set $A=x^2$, $B=y$, 
$C=[x,y]$ inside
$\F_2\langle x,y\rangle$, and consider the associative subalgebra
$\FABC\subset \F_2\langle x,y\rangle$. Let $\LABC$ denote the ordinary
Lie algebra generated by $A,B,C$ inside $\FABC$. We put a weight-grading on $\LABC$ and
$\FABC$ by using the $x,y$-degree: $\wt(A)=2$, $\wt(B)=1$, $\wt(C)=2$.
Let $\LABC_n$ resp.~$\FABC_n$ denote the weight $n$ subspaces of  
$\LABC$ resp.~$\FABC$.
Let us show that we have the inclusions
\begin{equation}
\ogrt[n]\subseteq \grtF[n]\subset \Lie_{\F_2}(x,y)_n
\subset \LABC_n
\tag{4}
\end{equation}
inside $\F_2\langle x,y\rangle_n$ for $n\ge 2$, and that $\LABC$ is freely generated by $A,B,C$. 

The first two are inclusions by definition.  By Lazard elimination
([Bo], Ch. II, §2, Prop.~10), 
every element of $\Lie_{\F_2}(x,y)_n$ for $n\ge 2$ is a Lie polynomial in the 
elements $e_j=\ad(x)^j(y)$. Since $\ad(x)^2=\ad(x^2)$ in characteristic 2, 
we have
\[
e_{2i}=\ad(A)^i(B),\qquad
e_{2i+1}=\ad(A)^i(C),
\]
which gives the third inclusion.
Finally, under the substitution $A\mapsto x^2,\ B\mapsto y,\ C\mapsto[x,y]$, 
the leading words of the generators, in lexicographic order with $x>y$, 
are $xx,y,xy$. These form a prefix code (meaning than none of these words 
is a prefix of another word), 
 
showing that $\FABC$ is a free associative algebra (see Lemma 5 in the Appendix) 
and therefore
$\Lie_{\F_2}(A,B,C)$ is a free Lie algebra (by [Bo], {\itshape loc.~cit.}). 
\vskip .2cm
\noindent {\bfseries The $B$-filtration.} For each $n\ge 3$, put a 
decreasing filtration $F^\bullet$ on $\FABC_n$ by letting the
{\itshape $B$-valuation} $\val_B(p)$ of a non-zero polynomial of 
$\FABC$ denote the minimal $B$-degree of any monomial with non-zero
coefficient and taking
$\val_B(0)=+\infty$; for $r\ge 0$, we define
\begin{equation}
F^r\FABC_n=\{p\in \FABC_n\,\bigl|\, \val_B(p)\ge r\}.
\tag{5}
\end{equation}
We can restrict this to filtrations on the subspaces
$\LABC_n$ and $\grtF[n]$ of $\FABC$, setting 
\[
F^r\LABC_n=F^r\FABC_n\cap \LABC_n
\]
and
\[
F^r\grtF[n]=F^r\LABC_n\cap \grtF[n].
\]
Let $\gr_r^F\grtF[n]$ and $\gr_r^F\Lie_{\F_2}(A,B,C)_n$
denote the associated graded spaces for the filtration $F^\bullet$; then
because the filtration restricted to $\grtF$ is defined by intersection,
we have an injective morphism
\begin{equation}
\begin{aligned}\gr^F\grtF[n]&=\bigoplus_{r\ge 0} \gr_r^F\grtF[n]\ \hookrightarrow\
\bigoplus_{r\ge 0} \gr_r^F\Lie_{\F_2}(A,B,C)_n\\
&=\gr^F\Lie_{\F_2}(A,B,C)_n\simeq \Lie_{\F_2}(A,B,C)_n,\end{aligned}
\tag{6}
\end{equation}
where the last isomorphism is because the filtration on $\Lie_{\F_2}(A,B,C)_n$ is induced by the grading given by the $B$-degree.
We denote the image of the morphism (6) by $V_n$. 

For $\psi\in \grtF[n]$, we write $\Psi(A,C,B)$ for its expression in $\Lie_{\F_2}(A,B,C)_n$, 
hence \begin{equation}
\psi(x,y)=\Psi(x^2,[x,y],y).
\tag{7}
\end{equation}
and if $\psi\neq 0$, we set  $r=\val_B(\Psi)$, and write $\chi(A,C,B)$ for the component of $\Psi$ of $B$-degree $r$. The subspace $V_n$
is spanned by the elements $\chi(A,C,B)$ arising this way from
non-zero elements $\psi\in \grtF[n]$.
\vskip .3cm
\noindent {\bfseries \S 2. Statement of the three main propositions and proof of the
Main Theorem.}
\vskip .4cm
\noindent {\bfseries Proposition 1.} {\itshape For $n\ge 3$, we have the dimension equalities
\begin{equation}
\dim_{\F_2}V_n=\dim_{\F_2}\,\grtF[n]\ \ {\rm and}\ \ 
\dim_{\F_2}\,\ogrt[n]=\dim_\Q\,\grtQ[n].
\tag{8}
\end{equation}}\par
\vskip .4cm
\noindent {\bfseries Proposition 2.} [Prop.~4.4] {\itshape For any $n\geq0$, the surjective map
\[
\begin{aligned}{\rm ev}_{\!A}:\Lie_{\F_2}(A,B,C)_n&\rightarrow \Lie_{\F_2}(B,C)_n\\
{\rm ev}_{\!A}\bigl(P(A,C,B)\bigr)&=P(0,C,B)\end{aligned}
\]
induces an injective map on the subspace $V_n\subset \Lie_{\F_2}(A,B,C)$. 
In other words, if $\chi(A,C,B)\in V_n$, then
$\chi(0,C,B)=0$ implies that
$\chi=0$. }
\vskip .3cm
For $k\ge 0$, set $g_k=\ad(C)^k(B)\in \Lie_{\F_2}(B,C)$. 
Lazard elimination shows that the ideal generated by  $B$ in 
$\Lie_{\F_2}(B,C)$ is freely generated by these elements; it will be denoted
$\Lie_{\F_2}(g_0,g_1,\ldots)\subset
\Lie_{\F_2}(B,C)$.
Since 
for $n\geq 0$ and $\chi \in V_n$,
$\chi(0,C,B)$ is a Lie element of 
degree $>1$ in the variables $B,C$, one has 
$\chi(0,C,B)\in\Lie_{\F_2}(g_0,g_1,\ldots)$.  
However, we have the following stronger statement.
\vskip .3cm
\noindent {\bfseries Proposition 3.} [Prop.~5.3] {\itshape 
For $n\geq 0$ and $\chi \in V_n$,
we have
\[
\chi(0,C,B)\in \Lie_{\F_2}(g_1,g_2,\ldots).
\]}\par
\vskip .2cm
\noindent {\bfseries Proof of the Main Theorem.} 
By Lazard, 
the ordinary Lie algebra $\Lie_{\F_2}(g_1,g_2,\ldots)$ generated by
the elements $g_k=\ad(C)^k(B)$ for $k\ge 1$
inside $\Lie_{\F_2}(B,C)$ is free, and by definition of the $g_k$,
these elements satisfy $\wt(g_k)=2k+1$.  Therefore for all $n\ge 3$,
\begin{equation}
\Lie_{\F_2}(g_1,g_2,\ldots)_n\simeq \Lie_{\F_2}(\sigma_3,\sigma_5,\ldots)_n.
\tag{9}
\end{equation}
By the existence of an integral Hall basis for a free Lie algebra (cf. Bourbaki, Ch. II, §2 or Reutenauer, {\itshape Free Lie Algebras}, \S 4.2),
we have the equality of dimensions
\begin{equation}
\dim_{\F_2}\Lie_{\F_2}(\sigma_3,\sigma_5,\ldots)_n=\dim_{\Q}\,\Lie_{\Q}(\sigma_3,\sigma_5,\ldots)_n
\tag{10}
\end{equation}
for $n\ge 3$.
By Propositions 2 and 3, we have an injective map
\[
\begin{aligned}V_n&\rightarrow \Lie_{\F_2}(g_1,g_2,\ldots)_n\\
\chi(A,C,B)&\longmapsto \chi(0,C,B).\end{aligned}
\]
Thus 
we have
\begin{equation}
\begin{aligned}
\dim_\Q\grt[n]&=\dim_{\F_2}\ogrt[n]\le \dim_{\F_2}\grtF[n]=\dim_{\F_2}\,V_n\\
&\le 
\dim_{\F_2}\Lie_{\F_2}(\sigma_3,\sigma_5,\ldots)_n
=\dim_\Q\,\Lie_\Q(\sigma_3,\sigma_5,\ldots)_n
=\dim_\Q\,\Lie_\Q(g_1,g_2,\ldots)_n,\end{aligned}
\tag{11}
\end{equation}
where the two first equalities follow from (8), the first inequality follows 
from (4), the second inequality follows from the above injectivity and (9), 
the third equality follows from (10), and the last equality follows from the matching weights of the free generators $g_k$ and $\sigma_{2k+1}$. This
concludes the proof.  \hfill{$\square$}
\vskip .3cm
\noindent We note in passing that apart from the Main Theorem, Propositions 1, 
2 and 3 yield the result that the two versions of $\grt$ modulo 2 are 
equal\footnote[2]{This is not the case 
in general mod $p>2$; indeed, it was shown in [P] that the element $2[x,[x,[x,y]]]+2[y,[y,[x,y]]]+3[y,[x,[x,y]]]$ 
satisfies the defining relations of $\grt$ mod 5, but is not the reduction of any element of $\grtZ[4]$, which is in 
fact zero.}.
\vskip .3cm
\noindent {\bfseries Corollary.} {\itshape For $n\ge 3$, we have
$\grtF[n]=\ogrt[n]$, i.e.~every solution to the pentagon equation over $\F_2$
in weight $n$ is the reduction of a solution over $\Z$.} 
\vskip .2cm
\noindent {\bfseries Proof of the Corollary to Proposition 3.} 
Fix $n\ge 3$. It follows from (4) that 
$\ogrt[n]\subset \grtF[n]$. Combining (11) with the motivic lower bound, 
we see that all inequalities in (11) are in fact equalities, 
therefore $\dim_{\F_2}\ogrt[n]=\dim_{\F_2}\grtF[n]$, therefore 
$\ogrt[n]=\grtF[n]$.\hfill$\square$
\vskip .6cm
\noindent {\bfseries \S 3. Proofs of Propositions 1,2,3} 
\vskip .3cm
\noindent {\bfseries \S 3.1. Proof of Proposition 1.}  
The first equality follows because $V_n$ identifies with the associated graded of $\grtF[n]$ 
for the finite $B$-filtration.  
To prove the second 
equality, we recall the general statement: let $M,N$ be free $\Bbb Z$-modules and 
$f:M\to N$ be a morphism, let $f_{\Q} : M_{\Q}\to N_\Q$ and $\overline f : \overline M\to 
\overline N$ denote the tensor products of $f$ with $\Q$ and $\F_2$ (so $\overline M=M/2M$, 
etc.). Let $\overline{{\rm ker}(f)}$ denote the image of ${\rm ker}(f)$ under $M\rightarrow \overline{M}$. Then we have
\begin{equation}
\dim_{\Q}\ker(f_{\Q})={\rm rank}(\ker(f))=\dim_{\F_2}(\overline{\ker(f)})
\leq \dim_{\F_2}\ker(\overline f).
\tag{12}
\end{equation} Indeed,
the first equality of (12) follows 
from the fact that $\ker(f)\otimes\Q\to\ker(f_{\Q})$ is an isomorphism and the
freeness of $\ker(f)$, which itself follows from that of $M$. 
The second equality follows from $\overline{\ker(f)}=\ker(f)/2\ker(f)$, 
which follows from the divisibility of 
$\ker(f)$ in $M$, which follows from the freeness of $N$, and  the inequality 
follows from $\overline{\ker(f)}\subset \ker(\overline f)$. To prove the proposition, we apply 
this statement for $f$ being the pentagon map 
$\Lie_\Z(x,y)\to\t_4^{\Bbb Z}$, using the 
freeness of the weight components of $\Lie_\Z(x,y)$ and $\t_4^\Z$, which 
follow respectively from [Bo], Ch. II, §2, no. 11, Cor. and [Da], §1.5.2, p. 197.
Then $\overline{\ker(f)}=\ker(f)/2\ker(f)$ implies the first equality in  $\overline{\grt}=\grtZ/2\grtZ=\grtZ\otimes\F_2$, the second equality following the 
definition of $-\otimes\F_2$; this proves the statement of the footnote of \S1.
\hfill{$\square$}
\vskip .5cm
\noindent {\bfseries \S 3.2. Proof of Proposition 2.} 
Let
$T_4$ be the Lie subalgebra of $U\t_4$ generated by the nine elements $T_{0i}:=t_{0i}^2$
$(i=1,2,3)$,
 $u_{ij}=t_{ij}$ and $v_{ij}:=[t_{0i},t_{ij}]= [t_{0j},t_{ij}]$ 
for $(i,j)=(1,2),(1,3),(2,3)$. We observe that the generators of $T_4$ are
all primitive elements of $U\t_4$.
Let $\psi\in \grtF[n]$, and consider the pentagon relation (1) renumbered by $1,2,3,4\mapsto 0,1,2,3$.
For convenience, we reverse the order of the two arguments in the second and third terms, which we can thanks to the symmetry relation (3) in characteristic 2.

\begin{equation}
\psi(t_{01},t_{12})+\psi(t_{02}+t_{12},t_{23})+\psi(t_{01},t_{12}+t_{13})
+\psi(t_{12},t_{23})+\psi(t_{01}+t_{02},t_{13}+t_{23})=0,
\tag{13}
\end{equation}
which is the form of this relation originally introduced by Drinfeld.
Using (7), we will rewrite this relation in terms of $\Psi$. For each of the five pairs of arguments $(a,b)$  occurring in the $\psi$-terms of (13), the corresponding triple $(a^2,[a,b],b)$ is given in terms of the generators of $T_4$ as follows:
\begin{equation}
\begin{relations}
(a,b)=(t_{01},u_{12})\Rightarrow (a^2,[a,b],b)=(T_{01}
,v_{12},u_{12})\\
(a,b)=(t_{02}+u_{12},u_{23})\Rightarrow (a^2,[a,b],b)=(T_{02}
+v_{12}+u_{12}^2,v_{23}+[u_{12},u_{23}],u_{23})\\
(a,b)=(t_{01},u_{12}+u_{13})\Rightarrow (a^2,[a,b],b)=(T_{01}
,v_{12}+v_{13},u_{12}+u_{13})\\
(a,b)=(u_{12},u_{23})\Rightarrow (a^2,[a,b],b)=(u_{12}^2,[u_{12},u_{23}],u_{23})\\
(a,b)=(t_{01}+t_{02},u_{13}+u_{23})\Rightarrow (a^2,[a,b],b)=(T_{01}
+T_{02}
+v_{12},v_{13}+v_{23},u_{13}+u_{23}),\end{relations}
\tag{14}
\end{equation}
so by (7), the pentagon relation (13)
can be rewritten as follows in $U\t_4$
\[
\Psi(T_{01},v_{12},u_{12})+\Psi(T_{02}+v_{12}+u_{12}^2,v_{23}+[u_{12},u_{23}],u_{23})
+\Psi(T_{01},v_{12}+v_{13},u_{12}+u_{13})
\]
\begin{equation}
+\Psi(u_{12}^2,[u_{12},u_{23}],u_{23})
+\Psi(T_{01}+T_{02}+v_{12},v_{13}+v_{23},u_{13}+u_{23})=0.
\tag{15}
\end{equation}

\vskip .2cm
\noindent {\bfseries Definition.} For any polynomial $\beta$ in a free associative algebra on generators $t_1,\ldots,t_n$, we define the valuation
${\rm val}_S(\beta)$ with respect to a subset $S$ of $\{t_1,\ldots,t_n\}$ to be 
$+\infty$ if $\beta=0$, and the minimum of the degrees with respect to $S$ of the 
nonzero homogeneous components of $\beta$ otherwise.  By restriction, 
${\rm val}_S$ defines a valuation on the free Lie algebra $\Lie_{\F_2}(t_1,\ldots,t_n)$. 
\vskip .2cm
The proof of Proposition 2 is essentially based on the following lemma, which presents basic statements about the structure of the Lie algebra $T_4$ proved using only elementary braid identities (the proof is deferred to the Appendix). 
\vskip .3cm
\noindent {\bfseries Lemma 4.} {\itshape
(i) Let $L_3$, $L_2$ and $L_1$ be the three Lie subalgebras of $T_4$ defined by 
\[
L_3=\Lie_{\F_2}(T_{03},u_{13},u_{23},v_{13},v_{23}),\ \ L_2=\Lie_{\F_2}(T_{02},u_{12},v_{12}),\ \ L_1=\F_2T_{01}.
\]
Then for $i=1,2,3$, the $L_i$ are free on the indicated generators.
 The Lie algebra $T_4$ has the structure
of a triple semi-direct 
product\footnote[3]{\normalfont
This decomposition reflects the standard decomposition
$\t_4=\f_3{\Bbb o}(\f_2{\Bbb o}\f_2)$ with $\f_i=\Lie_{\F_2}(t_{0i},\ldots,t_{i-1,i})$; each $L_i$ is the intersection of $T_4$ with the natural image of $U\f_i$ in $U\t_4$, as follows immediately from the proof of Lemma 4 (i) in the Appendix.}
\begin{equation}
T_4=L_3{\Bbb o}(L_2{\Bbb o} L_1),
\tag{16}
\end{equation}
 where the explicit semi-direct action is given
in (32), (33). Consequently, every element $\beta \in T_4$ 
can be written uniquely in normal form as a sum of two Lie polynomials and a 
linear term:
\begin{equation}
\beta=\beta_1(T_{03},u_{13},u_{23},
v_{13},v_{23})+\beta_2(T_{02},u_{12},v_{12})+\epsilon T_{01}
\tag{17}
\end{equation}
with $\epsilon\in \F_2$.
\vskip .1cm\noindent
(ii)  For $\beta\in T_4$, we define the $u$-valuation ${\rm val}_u(\beta)$ by
\[
{\rm val}_u(\beta)={\rm min}\bigl({\rm val}_{\{u_{13},u_{23}\}}(\beta_1),{\rm val}_{u_{12}}(\beta_2),{\rm val}_\emptyset(\epsilon T_{01}
)\bigr)
\]
for $\beta_1,\beta_2$ and $\epsilon T_{01}
$ as in (17).
The $u$-valuation
defines a decreasing Lie algebra filtration $F_u^\bullet$ 
of $T_4$, where $F_u^bT_4$ is the subspace of all elements of $T_4$ of $u$-valuation
$\ge b$.
In the associated graded Lie algebra $\gr_uT_4$, let
$\overline T_{0i},\overline v_{ij}$ (resp. $\overline u_{ij}$) be the classes in 
$\gr_u^0(T_4)$ (resp. $\gr_u^1(T_4)$) of $T_{0i},v_{ij}$ (resp. $u_{ij}$), let 
$\overline{L}_i$ be the Lie subalgebra generated by $\overline T_{0i},\overline v_{ji},
\overline u_{ji}$ ($j<i$). Then these elements freely generate these Lie algebras, and 
one has a semi-direct product decomposition analogous to (16) with $\overline L_i$ in place
of $L_i$, where the explicit actions are given in (34), (35).
\vskip .3cm\noindent
(iii) Let
$J$ be the Lie ideal $\langle \overline{T}_{01},\overline{T}_{02},\overline{u}_{12}\rangle$ in $\gr_uT_4$. Then the following relations hold in the quotient $\gr_uT_4/J$: \begin{equation}
[\overline{v}_{12},\overline{v}_{13}+\overline{v}_{23}]
=[\overline{v}_{12},\overline{u}_{13}+\overline{u}_{23}]=0.
\tag{18}
\end{equation}
Furthermore, the Lie algebra $\gr_uT_4/J$ has a semi-direct product
decomposition into three factors freely generated by the indicated elements:
\begin{equation}
\gr_uT_4/J \simeq \bigl(\Lie_{\F_2}(\overline{v}_{12},\overline{v}_{23},\overline{u}_{23})
\rtimes\Lie_{\F_2}(\overline{w}_1,\overline{w}_2)\bigr) \oplus\F_2\overline{c}
\tag{19}
\end{equation}
where the new generators are defined by 
$\overline{w}_1=\overline{v}_{12}+\overline{v}_{13}+\overline{v}_{23}$, $\overline{w}_2=\overline{u}_{13}+\overline{u}_{23}$ and $\overline{c}
=\overline{T}_{03}+\overline w_1$.}


\vskip .2cm
Using this, we now complete the proof of Proposition 2 (an alternative derivation of Steps 1 and 2 is given at the end of the Appendix).
\vskip .2cm
\noindent {\itshape Step 1.}
We show that all five terms of (15) lie in  $F^rT_4$. To see  that they lie in $T_4$, we note that
this is clear for the first, third and fifth terms since $\Psi$ is a Lie polynomial and the three arguments of these terms all lie in $T_4$.
As for the remaining
two terms, their last two arguments are in $T_4$, but their first argument 
is the sum of an element of $T_4$ with $u_{12}^2$, which is not in $T_4$.
However, as $\Psi(A,C,B)$ has no linear term in $A,B$ or $C$  (since $\psi$ is of 
degree $\ge 3$ and $A,B,C$ all have 
weight $1$ or $2$), we can expand the second and fourth terms of (15) as sums of Lie 
monomials $L$ in  $u_{12}^2$ and 
elements of
$T_4$, with none of the monomials $L$ being $u_{12}^2$ itself. 
Replacing in such a monomial, any occurrence of $[u_{12}^2,-]$ (resp. $[-,u_{12}^2]$) by 
$[u_{12},[u_{12},-]]$ (resp. $[[-,u_{12}],u_{12}]$), one obtains a Lie monomial involving only generators 
of $T_4$ (as any occurrence of $u_{12}^2$ is involved in such a bracket), and equal to the initial monomial
since ${\rm ad}(u_{12}^2)={\rm ad}(u_{12})^2$ mod 2. Thus $L\in T_4$, 
and so the second and 
fourth terms of (15) do lie in $T_4$ 
even though their first arguments do not. 

Finally, all five terms of (15) lie in $F^rT_4$; indeed they all have $u$-valuation $\ge r$ (as defined in Lemma 4~(ii)) because $\Psi$ does, and because the arguments in the third ($B$) slot of each term have $u$-valuation $\ge 1$.

\vskip .2cm
\noindent {\itshape Step 2.} We pass to $\gr_uT_4$, and compute the classes of each term of (15) modulo $F_u^{r+1}T_4$.
The first, third and fifth terms of (15) have $u$'s only in the $B$-slot,
so they contribute exactly $\chi$ of the same arguments, or rather of their classes in $\gr_uT_4$.
In the second term, one expands each of the above Lie monomials $L$ as a sum of 
Lie monomials where the arguments are generators of $T_4$, $[u_{12},u_{23}]$ or $u_{12}^2$, and applies the above procedure, resulting in Lie monomials where the arguments are the same 
generators of $T_4$, $[u_{12},u_{23}]$ or $u_{12}$; 
the final argument $u_{23}$ already provides $u$-valuation $r$, 
so one can drop the monomials corresponding to arguments with of $T_4$ of positive $u$-degree in the first and 
second arguments, namely $u_{12}^2$ and $[u_{12},u_{23}]$. The class of 
the remaining term is equal to $\chi(\overline{T}_{02}+\overline{v}_{12},\overline{v}_{23},\overline{u}_{23})$. 
As for the fourth term, it drops out completely since it already lies in
$F_u^{r+1}T_4$, since $\Psi$ having no linear term means it has no term in $B$ alone, so the $u$-valuation of every monomial is $>r$. 

Since the left-hand side of (15) is equal to $0$, its class in 
$F_u^rT_4/F_u^{r+1}T_4$ must also be zero, 
and we obtain the following relation on $\chi$:
\[
\chi(\overline{T}_{01},\overline{v}_{12},\overline{u}_{12})+\chi(\overline{T}_{02}+\overline{v}_{12},\overline{v}_{23},\overline{u}_{23})
+\chi(\overline{T}_{01},\overline{v}_{12}+\overline{v}_{13},\overline{u}_{12}+\overline{u}_{13})
\]
\begin{equation}
+\chi(\overline{T}_{01}+\overline{T}_{02}+\overline{v}_{12},\overline{v}_{13}+\overline{v}_{23},\overline{u}_{13}+\overline{u}_{23})=0
\ {\rm in}\ \gr_u^rT_4.
\tag{20}
\end{equation}

\noindent {\itshape Step 3.} We now pass to the quotient $\gr_uT_4/J$. Assume that $\chi(0,C,B)=0$. The equality (20) passes to the
same equality in the quotient Lie algebra 
$\gr_uT_4/J$ (cf.~Lemma 4 (iii)).  However, thanks to assumption 
$\chi(0,C,B)=0$, the first and third terms disappear, since 
$\overline{T}_{01}$ becomes $0$ in $\gr_uT_4/J$. 
But note that the fourth term
disappears as well, since it becomes $\chi(\overline{v}_{12},\overline{v}_{13}+\overline{v}_{23},\overline{u}_{13}+\overline{u}_{23})$
in the quotient, and the commutation assertions of Lemma 4 (iii) show that 
$\overline{v}_{12}$ commutes with both of the other arguments. There remains only
the second term, so (20) becomes just
\begin{equation}
\chi(\overline{v}_{12},\overline{v}_{23},\overline{u}_{23})=0\ \ {\rm in}\ \ \gr_uT_4/J.
\tag{21}
\end{equation}
But by Lemma 4 (iii), the three elements $\overline{v}_{12},\overline{v}_{23},\overline{u}_{23}$ generate
a free Lie algebra in $\gr_uT_4/J$, and thus (21) implies that
$\chi=0$, completing the proof of Proposition 2.\hfill{$\square$}

\vskip .4cm
\noindent {\bfseries \S 3.3. Proof of Proposition 3, after T.~Willwacher [W].} 
\vskip .3cm
Let $R=\F_2\langle B,C,Z\rangle/([C,Z])$, and let us introduce a new parameter 
$\varepsilon$ satisfying $\varepsilon^2=0$.  Set $S=R[\varepsilon]\simeq
R\oplus \varepsilon R$.  
 We equip $S$ with a bigrading as follows: the weight assigns to $B,Z,C,\varepsilon$ the degrees $1,1,0,0$, and the 
$B$-degree assigns to them $1,0,0,0$, checking that the defining relations 
$\varepsilon^2=[C,Z] =[\varepsilon,B]=[\varepsilon,Z]=[\varepsilon,C]=0$ 
are all homogeneous for both gradings. 

In characteristic 2, we have
$\frac{\partial}{\partial\varepsilon}(\varepsilon^2)=2\varepsilon=0$ 
so the derivation $\frac{\partial}{\partial\varepsilon}$ 
on the polynomial ring in 
$\varepsilon$ preserves the ideal $(\varepsilon^2)$ and descends to $S$. 
Let $X$ denote the induced derivation on $S$; it 
satisfies $X(P+\varepsilon Q)=Q$, so $X^2=0$.
Let $Y$ denote the endomorphism of $S$ given by left multiplication
\begin{equation}
Y(g)=(B+Z+\varepsilon C)g
\tag{22}
\end{equation}
for $g\in S$. Direct computation shows that 
\begin{equation}
[X,Y](g)=Cg.
\tag{23}
\end{equation}
Furthermore we have
\begin{equation}
Y^2(g) =\bigl((B+Z)^2+\varepsilon [B,C]\bigr)g
\tag{24}
\end{equation}
since the terms $2\varepsilon CZ$ and $\varepsilon^2C^2$ are both zero. 

Now, as above, let $\psi\in \grtF[n]$ and $A=x^2$, $B=y$, $C=[x,y]$.
Let $\Psi(A,C,B)=\Psi(x^2,[x,y],y)=\psi(x,y)$, let $r=\val_B(\Psi)$, and
let $\chi(A,C,B)$ be the part of $\Psi$ of $B$-degree $r$. 
The symmetry relation (3) becomes $\psi(x,y)=\psi(y,x)$ in characteristic 2,
so we see that $\Psi(x^2,[x,y],y)=\Psi(y^2,[x,y],x)$.  Therefore, by applying the morphism $x\mapsto X,y\mapsto Y$ and 
using $X^2=0$, we see that
\begin{equation}
\Psi(0,[X,Y],Y)=\Psi(Y^2,[X,Y],X)
\tag{25}
\end{equation}
as endomorphisms of $S$. We will apply both of these operators to the element
1 and compare the results after setting $\varepsilon=0$. 

The three operators $X,[X,Y],Y^2$ act on an element $P+\varepsilon Q\in S$ via the formulas
\begin{equation}
\begin{relations}X(P+\varepsilon Q)=Q\\\relax
[X,Y](P+\varepsilon Q)=CP+\varepsilon CQ\\
Y^2(P+\varepsilon Q)=(B+Z)^2P+\varepsilon((B+Z)^2Q+[B,C]P).\end{relations}
\tag{26}
\end{equation}
Define
\begin{equation}
\nu(P+\varepsilon Q)=\min(\val_B(P),\val_B(Q)-1)
\tag{27}
\end{equation}
(with $+\infty-1=+\infty)$, so that in particular $\nu(P)\ge \nu(P+\varepsilon Q)$. 
By (26), $X$ raises $\nu$ by at least one, while $[X,Y]$ and $Y^2$ do not 
decrease it. For $Y^2$, this uses the fact that multiplication by 
$(B+Z)^2$ does not decrease the $B$-valuation and that $[B,C]P$ has 
$B$-valuation at least $\val_B(P)+1$. 
Expand the right-hand operator of (25) as a sum of monomials in the three arguments,
and apply each monomial to 1. Since $\nu(1)=0$ and each monomial on the right of (25) contains at least 
$r$ occurrences of $X$, we have 
$\nu \bigl(\Psi(Y^2
,[X,Y],Y)(1)\bigr)\ge r$,
and thus, by the remark following (27), 
\begin{equation}
\val_B \bigl(\Psi(Y^2,[X,Y],Y)(1)|_{\varepsilon=0}\bigr)\ge r.
\tag{28}
\end{equation}

On the left of (25), the two operators $Y$ and $[X,Y]$ both act by left 
multiplication, so evaluating $\Psi(0,[X,Y],Y)$ at $1$ and setting 
$\varepsilon=0$ simply gives $\Psi(0,C,B+Z)$. Its weight $r$ component (for
the grading where $B$ and $Z$ are of weight $1$ and $C$ of weight $0$) 
is then $\chi(0,C,B+Z)$, so we have the equality
\begin{equation}
\hbox{weight $r$ component of }\Psi(0
,[X,Y],Y)(1)|_{\varepsilon=0}=\chi(0,C,B+Z).
\tag{29}
\end{equation}
Thus by (25), (28) and (29), and using the fact that the $B$-valuation 
of an element is not larger than that of any of its homogeneous components, 
we have $\val_B\bigl(\chi(0,C,B+Z)\bigr)\ge r$. 
By (29), $\chi(0,C,B+Z)$ is homogeneous of weight $r$; as the weight is 
the sum of the $B$-degree and the $Z$-degree, the latter relation implies that it is
homogeneous of $B$-degree $r$ and of 
$Z$-degree $0$, therefore it is fixed under the endomorphism of 
$R$ given by $Z\mapsto 0$ and $B,C\mapsto B,C$, so we have 
\begin{equation}
\chi(0,C,B+Z)=\chi(0,C,B).
\tag{30}
\end{equation}

Let ${\rm Lie}_{\F_2}(B,C,Z)$ denote the free Lie algebra on $B,C,Z$. 
By Lazard elimination, its ideal generated by $B,Z$ 
is freely generated by $g_j=\ad(C)^j(B)$ and $z_j=\ad(C)^j(Z)$ for 
$j\ge0$. 
Since a complement of this ideal in $\Lie_{\F_2}(B,C,Z)$ is 
$\F_2C$, it follows that this Lie algebra is the semi-direct product 
$\Lie_{\F_2}(g_0,g_1,...;z_0,z_1,...)\rtimes\F_2C$, with brackets 
$[C,g_i]=g_{i+1}$, $[C,z_i]=z_{i+1}$. The element  $[C,Z]$ is identified with
$z_1$, therefore the ideal $([C,Z])$ of $\Lie_{\F_2}(B,C,Z)$
is the ideal of the above semi-direct product generated by $z_1$, 
which 
is equal to the ideal of 
$\Lie_{\F_2}(g_0,g_1,...;z_0,z_1,...)$ generated by $z_j,j\geq1$, as follows from the 
fact that for a Lie algebra $\frak{b}$  acting on a Lie algebra $\frak{a}$ and a vector subspace $V$  of $\frak a$, the ideal in $\frak{a}\rtimes\frak{b}$ generated by $V$ is
equal to the ideal in $\frak{a}$ generated by $U\frak{b}\cdot V$ (notation in which the action 
of $U\frak b$ on $\frak{a}$ is implied).
Therefore, identifying $z_0=Z$,
$\Lie_{\F_2}(B,C,Z)/([C,Z])$ is the semi-direct product
 $\Lie_{\F_2}(Z,g_0,g_1,...)\rtimes\F_2 C$, with brackets
$[C,g_i]=g_{i+1}$, $[C,Z]=0$, and where $Z,g_0,g_1,...$ freely generate
 $\Lie_{\F_2}(Z,g_0,g_1,..)$.

By degree reasons, $\chi(0,C,B)$ belongs to the ideal of ${\rm Lie}_{\F_2}(B,C)$ 
generated by
$B$; by Lazard elimination, this ideal is the free Lie algebra ${\rm Lie}_{\F_2}(g_0,g_1,\ldots)$, 
 where 
$g_j = {\rm ad}(C)^j(B)$; then
$\chi(0,C,B)=F(g_0,g_1,\ldots)$, where $F$ lies in this free Lie algebra.
The morphisms $\Lie_{\F_2}(B,C)\to\Lie_{\F_2}(B,C,Z)$ given by 
$(B,C)\mapsto(B,C)$ and $(B,C)\mapsto(B+Z,C)$  then induce morphisms 
$\Lie_{\F_2}(g_0,g_1,...)\to\Lie_{\F_2}(g_0,g_1,...;z_0)$, respectively given by 
$(g_0,g_1,...)\mapsto (g_0,g_1,...)$ and $(g_0,g_1,...)\mapsto (g_0+z_0,g_1,...)$. (30)
then implies
\begin{equation}
F(g_0+z_0
,g_1,\ldots)=F(g_0,g_1,\ldots),
\tag{31}
\end{equation}
(equality in $\Lie_{\F_2}(g_0,g_1,...;z_0)$). By its freeness, this Lie 
algebra admits a morphism by $\Lie_{\F_2}(g_0,g_1,...)$, where $z_0\mapsto g_0$ and 
$g_i\mapsto g_i$ for any $i$. The image of (31) by this morphism is then,
given that the characteristic is 2, $F(0,g_1,\ldots)=F(g_0,g_1,\ldots),$
proving Proposition 3.\hfill{$\square$}

\vskip .8cm
\noindent {\bfseries Appendix.}
\vskip .3cm
\noindent {\bfseries Lemma 5.} {\itshape Let $S$ be a totally ordered alphabet, let 
$F\subset \F_2\langle S\rangle$ be a family of nonzero homogeneous elements of positive degree such that the leading 
monomials of $F$ form a prefix code (i.e., none of these monomials is a prefix of 
another one). Then $F$ is algebraically free.}
\vskip .2cm
\noindent {\bfseries Proof.} The leading monomials of the elements of $F$ are in particular distinct. Since each element of $F$ is homogeneous, the leading monomial of any product of elements of $F$ is the concatenation of their leading monomials. Let us 
equip $F$ with the total order induced by the lexicographic order of their leading monomials.
This induces a lexicographic order on the monomials in $F$, which is preserved by the 
operation of replacing each element of $F$ by the corresponding word in $S$. A nonzero 
polynomial in the elements of $F$ then produces, after substitution, a polynomial in 
the elements of $S$ which has nonzero leading coefficients, which is therefore nonzero. \hfill{$\square$}

\vskip .5cm

\noindent {\bfseries Proof of Lemma 4.} The proof is 
in three steps:
we show first that $T_4$ is a triple semi-direct product of free 
Lie algebras ((i) of Lemma 4), then we prove that the $u$-filtration of $T_4$
is  
compatible with its Lie algebra structure and
that $\gr_uT_4$ is also a triple semi-direct product of free Lie algebras 
((ii) of Lemma 4),
and finally, modulo the ideal $J=\langle \overline{T}_{01},\overline{T}_{02},\overline{u}_{12}\rangle$,
we prove the key statements of Lemma 4 (iii).
\vskip .2cm
\noindent {\itshape Proof of (i).} 
We outline the proof as follows. 
We will prove that $L_2$ and $L_3$ are freely generated by the given generators (step (a)), that 
$L_1,L_2,L_3$ are in direct sum 
as vector subspaces of $T_4$ (step (b)),  
the inclusions $[L_i,L_j]\subset L_j$ for $i<j$,
(step (c)), and 
the (vector space) sum decomposition $T_4=L_3+L_2+L_1$ (step (d)).
The conjunction of steps (b) and (d) then gives the decomposition
$T_4=L_3\oplus L_2\oplus L_1$, and the statements of (i) follow.

\vskip .2cm
Step (a): take the lexicographic order $t_{03}>t_{13}>t_{23}$ in $U\f_3$. The leading words 
of the generators $T_{03},u_{13},u_{23},v_{13},v_{23}$ of 
$L_3$ are respectively $t_{03}^2,t_{13},t_{23},t_{03}t_{13},t_{03}t_{23}$. These form a 
prefix code, which by Lemma 5 implies that these elements are 
algebraically free, and therefore freely generate $L_3$.
The identical argument with $t_{02}>t_{12}$ in $U\f_2$, 
where the leading words of the generators $T_{02},u_{12},v_{12}$ of $L_2$ 
are $t_{02}^2,t_{12},t_{02}t_{12}$, shows that $L_2$ is also freely generated by these
generators. 
\vskip .1cm
Step (b). Let $\f_i:=\Lie_{\F_2}(t_{0i},...,t_{i-1,i})\subset \t_4$. 
For each $i\in\{1,2,3\}$, we have $L_i\subset U\f_i$. 
Denote by $(U\f_i)_+$ the augmentation ideal of the latter algebra; since 
all the generators of $L_i$ belong to it and $(U\f_i)_+$ is a Lie subalgebra of 
$U\f_i$, one has $L_i\subset (U\f_i)_+$.
By the standard decomposition $\t_4=\f_3\rtimes(\f_2\rtimes\f_1)$ (cf.~[Da]) and by 
Poincar\'e-Birkhoff-Witt, multiplication induces a vector-space isomorphism
$U\frak f_3\otimes U\frak f_2\otimes U\frak f_1
\xrightarrow{\sim} U\t_4$. The inverse images of $L_3,L_2,L_1$ in this tensor 
product are then respectively contained in $(U\f_3)_+\otimes 1\otimes 1$, $1\otimes (U\f_2)_+\otimes 1$ and $1\otimes 1\otimes (U\f_1)_+$. 
These spaces are in direct sum, so the same is true 
for $L_3$, $L_2$, $L_1$.

\vskip .1cm
Step (c):
We check by the elementary braid relations that 
\begin{equation}
\begin{relations}[T_{01},T_{02}]=[T_{02},v_{12}] +[u_{12},[T_{02},u_{12}]]\\\relax
[T_{01},u_{12}]=[T_{02}+v_{12},u_{12}]\\\relax
[T_{01},v_{12}]=[T_{02},v_{12}]+[[v_{12},u_{12}],u_{12}]\end{relations}\quad{\rm and}\quad
\begin{relations}[T_{01},T_{03}]=[T_{03},v_{13}] +[u_{13},[T_{03},u_{13}]]\\\relax
[T_{01},u_{13}]=[T_{03}+v_{13},u_{13}]\\\relax
[T_{01},u_{23}]=0\\\relax
[T_{01},v_{13}]=[T_{03},v_{13}]+[[v_{13},u_{13}],u_{13}]\\\relax
[T_{01},v_{23}]=[[T_{03}+v_{13},u_{13}],u_{23}]
\end{relations}
\tag{32}
\end{equation}
showing that $[L_1,L_2]\subset L_2$ and $[L_1,L_3]\subset L_3$. The inclusion $[L_2,L_3]\subset L_3$ is shown by the following relations, again obtained by
elementary braid calculations:
\[
\begin{relations}[T_{02},T_{03}]=[T_{03},v_{23}] +[u_{23},[T_{03},u_{23}]]\\\relax
[T_{02},u_{13}]=0\\\relax
[T_{02},u_{23}]=[T_{03}+v_{23},u_{23}]\\\relax
[T_{02},v_{13}]=[[T_{03}+v_{23},u_{23}],u_{13}]\\\relax
[T_{02},v_{23}]=[T_{03},v_{23}]+[[v_{23},u_{23}],u_{23}]\end{relations}\qquad\qquad \begin{relations}[u_{12},T_{03}]=0\\\relax
[u_{12},u_{13}]=[u_{13},u_{23}]\\\relax
[u_{12},u_{23}]=[u_{13},u_{23}]\\\relax
[u_{12},v_{13}]=[v_{13},u_{23}]+[u_{13},v_{23}]\\\relax
[u_{12},v_{23}]=[v_{13},u_{23}]+[u_{13},v_{23}]\end{relations}
\]
\begin{equation}
\begin{relations}[v_{12},T_{03}]=[T_{03},[u_{13},u_{23}]]\\\relax
[v_{12},u_{13}]=[u_{13},v_{23}]\\\relax
[v_{12},u_{23}]=[u_{23},v_{13}]\\\relax
[v_{12},v_{13}]=[v_{13},v_{23}]+[[v_{13},u_{23}]+[u_{13},v_{23}],u_{13}]
 +[u_{13},[T_{03},u_{23}]]\\\relax
[v_{12},v_{23}]=[v_{13},v_{23}]
 +[[v_{13},u_{23}]+[u_{13},v_{23}],u_{23}]
 +[[T_{03},u_{13}],u_{23}].\end{relations}
\tag{33}
\end{equation}

\vskip .1cm
Step (d): The bracket inclusions in Step (c) show that $L_3\oplus L_2\oplus 
L_1$ is a Lie subalgebra of $T_4$. It contains 
all nine generators of $T_4$, 
and therefore equals $T_4$. 

\vskip .2cm\noindent
{\itshape Proof of (ii).} 
We will prove the inclusions 
$[F^a_uL_i,F^b_uL_j]\subset F^{a+b}_uL_j$ for $i<j$
 for any $a,b\geq0$. 
This will imply that $[F_u^aT_4,F_u^bT_4]\subseteq F_u^{a+b}T_4$, so that $F_u$ is a filtration.

We use the general fact that if $L,M$ are graded free Lie algebras and $\rho:L\to 
{\rm Der}(M)$ is an action of $L$ on $M$, if $F^\bullet$ are the filtrations
on $L,M$ attached to their gradings, then one has $\rho(F^aL)(F^bM) \subset F^{a+b}M$  
whenever for any pair of generators $p,q$ of $L$ and $M$, one has 
${\rm val}(\rho(p)(q)) \geq {\rm deg}(p)+{\rm deg}(q)$.

Inspection shows that this condition is satisfied by the actions  
spelled out in (32),(33), 
which implies the relations
$[F^a_uL_i,F^b_uL_j]\subset F^{a+b}_uL_{j}$ for $i<j$

Next, observe that as a vector space, the associated graded $\gr_uT_4$ of $T_4$ for the 
$u$-filtration is the direct sum of the associated gradeds of the 
three free Lie algebras in (16). The semi-direct product structure passes to 
the associated graded, but the semi-direct relations simplify; in particular 
\begin{equation}
[\overline T_{01},\overline T_{02}]=[\overline T_{02},\overline v_{12}],\ \
[\overline T_{01},\overline u_{12}]=[\overline T_{02}+\overline v_{12},\overline u_{12}],\ \
[\overline T_{01},\overline v_{12}]=[\overline T_{02},\overline v_{12}],
\tag{34}
\end{equation}
The actions of $\overline T_{01},
\overline{T}_{02},\overline{u}_{12},\overline{v}_{12}$ on 
$\overline{T}_{03},\overline{u}_{13},\overline{u}_{23},\overline{v}_{13},\overline{v}_{23}$ are given by
\begin{equation}
\begin{relations}[\overline T_{01},\overline{T}_{03}]=[\overline T_{03},\overline v_{13}],\ [\overline{T}_{02},\overline{T}_{03}]=[\overline{T}_{03},\overline{v}_{23}],\\\relax
[\overline{u}_{12},\overline{T}_{03}]=0,\ [\overline{v}_{12},\overline{T}_{03}]=0\\\relax
[\overline T_{01},\overline{u}_{13}]=[\overline T_{03}+\overline v_{13},\overline u_{13}],\ [\overline{T}_{02},\overline{u}_{13}]=0,\\\relax
[\overline{u}_{12},\overline{u}_{13}]=[\overline{u}_{13},\overline{u}_{23}],\ [\overline{v}_{12},\overline{u}_{13}]=[\overline{u}_{13},\overline{v}_{23}]\\\relax
[\overline T_{01},\overline{u}_{23}]=0,\ [\overline{T}_{02},\overline{u}_{23}]=[\overline{T}_{03}+\overline{v}_{23},\overline{u}_{23}],\\\relax
[\overline{u}_{12},\overline{u}_{23}]=[\overline{u}_{13},\overline{u}_{23}],\ [\overline{v}_{12},\overline{u}_{23}]=[\overline{u}_{23},\overline{v}_{13}]\\\relax
[\overline T_{01},\overline{v}_{13}]=[\overline T_{03},\overline v_{13}],\ [\overline{T}_{02},\overline{v}_{13}]=0,\\\relax
[\overline{u}_{12},\overline{v}_{13}]=[\overline{v}_{13},\overline{u}_{23}]+[\overline{u}_{13},\overline{v}_{23}],\ [\overline{v}_{12},\overline{v}_{13}]=[\overline{v}_{13},\overline{v}_{23}]\\\relax
[\overline T_{01},\overline{v}_{23}]=0,\ [\overline{T}_{02},\overline{v}_{23}]=[\overline{T}_{03},\overline{v}_{23}],\\\relax
[\overline{u}_{12},\overline{v}_{23}]=[\overline{v}_{13},\overline{u}_{23}]+[\overline{u}_{13},\overline{v}_{23}],\ [\overline{v}_{12},\overline{v}_{23}]=[\overline{v}_{13},\overline{v}_{23}].\end{relations}
\tag{35}
\end{equation}

\noindent {\itshape Proof of (iii).}
We now pass from $\gr_uT_4$ to its quotient $\gr_uT_4/J$ by the 
Lie ideal generated by the three elements $\overline{T}_{01},\overline{T}_{02},\overline{u}_{12}$. 
The Lie algebra $\gr_uT_4/J$ is generated
by the five generators with index 3 and the remaining generator $\overline{v}_{12}$. 
Simply by inserting $\overline{T}_{01}=\overline{T}_{02}=\overline{u}_{12}=0$ into the relations in (35), 
we see that the relations between these generators in 
$\gr_uT_4/J$ are the following: 
\begin{equation}
\begin{relations}
[\overline{T}_{03},\overline{v}_{13}]= 
[\overline{T}_{03}+\overline{v}_{13},\overline{u}_{13}]= 
[\overline{T}_{03},\overline{v}_{23}]=\\
 
[\overline{T}_{03}+\overline{v}_{23},\overline{u}_{23}]= 
[\overline{u}_{13},\overline{u}_{23}]= 
[\overline{v}_{12},\overline{T}_{03}]=0,\\\relax
[\overline{v}_{13},\overline{u}_{23}]=[\overline{u}_{13},\overline{v}_{23}],\
[\overline{v}_{12},\overline{u}_{13}]=[\overline{u}_{13},\overline{v}_{23}],\ 
[\overline{v}_{12},\overline{u}_{23}]=[\overline{u}_{23},\overline{v}_{13}],\\\relax
[\overline{v}_{12},\overline{v}_{13}]=[\overline{v}_{13},\overline{v}_{23}],\ 
[\overline{v}_{12},\overline{v}_{23}]=[\overline{v}_{13},\overline{v}_{23}].\end{relations}
\tag{36}
\end{equation}
from which one derives (18) without further ado. 

Rewriting these in the variables $\overline{v}_{12},\overline{v}_{23},\overline{u}_{23},w_1,w_2,c$ of the
statement, we obtain the following presentation for $\gr_uT_4/J$:
\begin{equation}
\begin{relations}[c,X]=0\ {\rm for}\ X=\overline{v}_{12},\overline{v}_{23},\overline{u}_{23},w_1,w_2\\\relax
[w_1,\overline{v}_{12}]=0,\ 
[w_1,\overline{v}_{23}]=0,\ 
[w_1,\overline{u}_{23}]=[\overline{u}_{23},\overline{v}_{23}]\\\relax
[w_2,\overline{v}_{12}]=0,\ 
[w_2,\overline{u}_{23}]=0,\ 
[w_2,\overline{v}_{23}]=[\overline{v}_{12},\overline{u}_{23}]+[\overline{u}_{23},\overline{v}_{23}],\end{relations}
\tag{37}
\end{equation}
proving (19).
This completes the proof of Lemma 4 (iii).\hfill{$\square$}

\vskip .5cm
\noindent {\bfseries Alternative proof of steps 1 and 2 of Proposition 2.}
The first, third and fifth terms of (15) are the images of 
$\Psi$ by morphisms $\Lie_{\F_2}(A,C,B)\to T_4$, which are 
compatible with the filtrations on both sides ($B$-filtration and $u$-filtration). 
That these terms belong to $F^rT_4$ then follows from  
$\Psi\in F^r_B\Lie_{\F_2}(A,C,B)$. Their classes in $\gr_u^rT_4$
are then the images of the class of $\Psi$ in $\gr^r_B\Lie_{\F_2}(A,C,B)$, namely 
$\chi(A,C,B)$, by the associated graded morphism $\gr_B\Lie_{\F_2}(A,C,B)\to \gr_u T_4$, 
which takes $A,C$ (resp. $B$) to the classes of the $A,C$- (resp. $B$)-arguments 
in $\gr_u^0T_4$ (resp. $\gr_u^1T_4$) of the first, third and fifth terms. 
The classes the first, third and fifth terms
are therefore obtained by replacing $\Psi$ with $\chi$ and the $A,C$- 
(resp. $B$)-arguments with these classes.

The fact that the inclusion  
$\Lie_{\F_2}(k_0,...,l_0,...)\subset \Lie_{\F_2}(A,C,B)$ is an equality in weight $\geq3$, 
where $k_i:={\rm ad}(A)^i(C)$, $l_i:={\rm ad}(A)^i(B)$ (Lazard), yields $F_\Psi$ in the 
former Lie algebra with $\Psi(A,C,B)=F_\Psi(k_0(A,C,B),...,l_0(A,C,B),...)$; 
the substitution of the arguments of the second (resp. fourth) term in this equality 
identifies this term with 
the evaluation of $F_\Psi$ at 
$k_i:=(\ad (T_{01}+v_{12})+\ad(u_{12})^2)^i(v_{23}+[u_{12},u_{23}])$ and 
$l_i:=(\ad (T_{01}+v_{12})+\ad(u_{12})^2)^i(u_{23})$
(resp. $k_i:=\ad(u_{12})^{2i}([u_{12},u_{23}])$, $l_i:=\ad(u_{12})^{2i}(u_{23})$), using $\ad(u_{12}^2)=\ad(u_{12})^2$ in characteristic 2;  
these arguments belonging to $T_4$ and $F_\Psi$ being Lie then implies the second (resp. 
fourth) term lying in $T_4$. As the above-mentioned Lie algebra inclusion 
is compatible with the $h$- and $B$-valuations, the $l$-valuation of $F_\Psi$ is $r$;  
the second and fourth term lying in $F^rT_4$ then follows from each $l$-argument in 
the above-mentioned substitution in $F_\Psi$ having $u$-valuation $\geq1$ and from 
Lemma 4 (ii).

Then $F_\chi$ is the $l$-degree $r$ part of $F_\Psi$ 
(as the assignment $\Psi\mapsto F_\Psi$ is compatible with the $B$- and $l$-degrees), 
the classes in $\gr_u^rT_4$ of these terms are obtained by replacing $F_\Psi$ with $F_\chi$ 
and the evaluations of the $k_i$- (resp. $l_i$)-arguments by their classes in 
$\gr_u^0T_4$ (resp. $\gr_u^1T_4$). These classes are therefore  
\[
F_\chi(
\ad (\overline T_{01}+\overline v_{12}))^i(\overline v_{23}),
(\ad (\overline T_{01}+\overline v_{12}))^i(\overline u_{23}))=\chi(\overline T_{01}+\overline v_{12},
\overline{v}_{23},\overline{u}_{23})\in \gr_u^rT_4
\]
for the second term and 
\[
F_\chi(0,\ad (0)^i(\overline u_{23}))=\chi(0,
0,\overline{u}_{23})=0\in \gr_u^rT_4
\]
for the fourth term.

\vskip .5cm
\noindent {\bfseries References}
\vskip .3cm
\noindent [Bo] N.~Bourbaki, \'El\'ements de math\'ematiques. 
Groupes et alg\`ebres de Lie, chap. 2 et 3, Hermann, Paris, 1972. 
Reprinted by Springer, Berlin, 2006.
\vskip .3cm
\noindent [B] F.~Brown, Mixed Tate motives over $\Z$, {\itshape Annals of Math.}, {\bfseries 175}, 
949--976 (2012).
\vskip .3cm
\noindent [Da] J. Darn\'e, Braids, inner automorphisms and the Andreadakis problem. 
{\itshape Annales de l'Institut Fourier,} 75(1):185--227, 2025.
\vskip .3cm
\noindent [De] P. Deligne, {\itshape Le groupe fondamental de la droite projective moins trois points,} in {\itshape Galois Groups
over $\Bbb Q$,} Mathematical Sciences Research Institute Publications, vol. 16, Springer, New York,
1989, pp. 79--297.
\vskip .3cm
\noindent [D] V.G.~Drinfeld, On quasitriangular quasi-Hopf algebras and a 
group closely connected with ${\rm Gal}(\overline{\Q}/\Q)$, {\itshape Leningrad 
Math. J.} {\bfseries 2} (1991), 829--860; Russian original 1990.
\vskip .3cm
\noindent [F] H.~Furusho, Pentagon and hexagon equation, {\itshape Annals of Math.}, {\bfseries 171 no. 1}, 545--556 (2010).
\vskip .3cm
\noindent [G1] A.B.~Goncharov, Multiple polylogarithms and mixed Tate motives, 
preprint (2001), arXiv:\allowbreak{}math/0103059.
\vskip .3cm
\noindent [G2] A.B.~Goncharov, Galois symmetries of fundamental groupoids and 
noncommutative geometry, {\itshape Duke Math. J.} {\bf128} (2005), no. 2, 209--284.
\vskip .3cm
\noindent [H] M. Hirose, Confluence relations, Hoffman basis over $\Z_2$ and the Deligne-Drinfeld conjecture, arXiv:\allowbreak{}2610.23179, 2026.
\vskip .3cm
\noindent [I] Y.~Ihara, On the stable derivation algebra associated with some 
braid groups, {\itshape Israel J. Math.} {\bfseries 80} (1992), 135--153.
\vskip .3cm
\noindent [OAI] OpenAI, The Deligne-Drinfeld conjecture. OpenAI Math Release preprint
OAI:The-Deligne-Drinfeld-conjecture-September-23-2026, 2026.
\vskip .3cm
\noindent [P] M.~Podkopaeva, On the Jacobson element and generators of the Lie algebra $\grt$ in nonzero characteristic, {\itshape Journal of Lie Theory} {\bfseries 21 no. 1}
  (2011), 71-78.
\vskip .3cm
\noindent [W] T.~Willwacher, The Deligne-Drinfeld conjecture after OpenAI,
arXiv:\allowbreak{}2610.15592, 2026.
\vskip 1cm




\end{document}